\documentclass[a4paper,twoside,10pt, reqno]{amsart}

\usepackage[T1]{fontenc}   
\usepackage{lmodern}       
\usepackage{microtype}     
\usepackage[headings]{fullpage}

\makeatletter
\def\@evenhead{\normalfont\scriptsize\hfil\leftmark\hfil}
\def\@oddhead{\normalfont\scriptsize\hfil\rightmark\hfil}
\def\@evenfoot{\normalfont\scriptsize\hfil\thepage\hfil}
\def\@oddfoot{\normalfont\scriptsize\hfil\thepage\hfil}
\makeatother

\usepackage{amssymb, amsfonts, amsbsy, amsmath, amsthm}
\usepackage{paralist}
\usepackage{mathrsfs}
\usepackage{upgreek}
\usepackage{MnSymbol}
\usepackage{tikz}
\usepackage{tikz-cd}
\usepackage[all,cmtip, color]{xy}
\usepackage{stmaryrd} 
\usepackage{mathtools} 
\usepackage{colonequals}
\usepackage{enumitem} 

\setlist{nosep}

\usepackage{geometry}
\usepackage[onehalfspacing]{setspace}

\usepackage{color}

\definecolor{darkblue}{rgb}{0,0,.5}

\usepackage{xurl}
\usepackage[colorlinks,linkcolor=darkblue,citecolor=darkblue,urlcolor=darkblue]{hyperref}

\usepackage[capitalise]{cleveref} 

\newcommand{\ts}{0.45}   

\newcommand{\dotsup}{
	child { node[coordinate] {} }
	child { node[coordinate] {} }
	child { node[coordinate] {} }
}

\usepackage{eqparbox}
\usepackage[numbers]{natbib}
\usepackage{url}

\DeclareMathOperator{\coker}{coker}
\DeclareMathOperator{\im}{im}
\DeclareMathOperator{\id}{id}
\DeclareMathOperator{\pr}{pr}
\DeclareMathOperator{\res}{res}
\DeclareMathOperator{\Gal}{Gal}
\DeclareMathOperator{\Aut}{Aut}
\DeclareMathOperator{\Hom}{Hom}
\DeclareMathOperator{\End}{End}

\DeclareMathOperator{\GL}{GL}
\DeclareMathOperator{\colim}{colim}
\DeclareMathOperator{\Spec}{Spec}

\DeclareMathOperator{\tors}{tors}
\DeclareMathOperator{\Zar}{Zar}
\DeclareMathOperator{\Ann}{Ann}
\DeclareMathOperator{\GSp}{GSp}
\DeclareMathOperator{\MT}{MT}
\DeclareMathOperator{\geo}{geom}
\DeclareMathOperator{\ari}{arith}

\newcommand{\gari}{G^{\ari}}
\newcommand{\ggeo}{G^{\geo}}
\newcommand{\bzar}{\overline{\langle b \rangle}}

\DeclareMathOperator{\et}{\acute{e}t}

\newcommand{\C}{{\mathbb C}}

\newcommand{\N}{{\mathbb N}}
\newcommand{\Q}{{\mathbb Q}}

\newcommand{\Z}{{\mathbb Z}}

\newcommand{\calE}{\mathcal{E}}
\newcommand{\calO}{\mathcal{O}}

\newcommand{\rmH}{\mathrm{H}}
\newcommand{\rmT}{\mathrm{T}}
\newcommand{\rmV}{\mathrm{V}}

\newcommand{\scrA}{\mathscr{A}}

\theoremstyle{plain}
\newtheorem{theorem}{Theorem}[section]
\newtheorem{proposition}[theorem]{Proposition}
\newtheorem{lemma}[theorem]{Lemma}
\newtheorem{corollary}[theorem]{Corollary}

\newtheorem{mainthm}{Theorem}

\crefname{mainthm}{Theorem}{theorems}

\theoremstyle{definition}
\newtheorem{definition}[theorem]{Definition}

\newtheorem{remark}[theorem]{Remark}

\AddToHook{env/lemma/begin}{\crefalias{theorem}{lemma}}
\AddToHook{env/proposition/begin}{\crefalias{theorem}{proposition}}
\AddToHook{env/corollary/begin}{\crefalias{theorem}{corollary}}
\AddToHook{env/definition/begin}{\crefalias{theorem}{definition}}
\AddToHook{env/remark/begin}{\crefalias{theorem}{remark}}
\AddToHook{env/example/begin}{\crefalias{theorem}{example}}

\title{An open image theorem for arboreal Galois representations attached to abelian varieties}
\author{Leonie Johanna Nienhaus}

\address{Leonie Nienhaus, Institut für Mathematik, Johann Wolfgang Goethe-Universit{\"a}t, Robert-Mayer-Str. 6-8, 60325 Frankfurt am Main, Germany}
\email{nienhaus@math.uni-frankfurt.de}
\date{December 21, 2026}

\begin{document}
	\begin{abstract}
		This paper provides a study of the arithmetic dynamics of the multiplication by a prime map on an abelian variety over a finitely generated field $K$ over $\Q$.
		We show that the image of the arboreal Galois representation attached to an abelian variety $A$ over $K$ with a $K$-rational point $b$ is as large as possible, meaning having finite index in the arithmetic iterated monodromy group, if and only if the forward orbit of $b$ is Zariski dense in $A$. 
	\end{abstract}
\maketitle
\vspace{-\medskipamount}
\section{Introduction}

The goal of this paper is to give an arboreal analogue of Serre's open image theorem for abelian varieties over finitely generated fields of characteristic $0$.
Serre's open image theorem, see \cite{serre-openimage}, states that the Galois representation on the torsion of an elliptic curve $E$ over a number field has an open image inside $\GL_2(\hat{\Z})$ if and only if $E$ has no complex multiplication (CM).

Let $K$ be a field of characteristic $0$.
We choose an algebraic closure $\overline K$ and denote the absolute Galois group of $K$ as $\Gal_K$. 
Assume $A$ is an abelian variety over $K$ and $b$ a $K$-rational point.
We fix a prime number $\ell$ and
write $A[\ell^n]$ for the $\overline{K}$-points of the kernel of the multiplication $[\ell^n] \colon A \to A$.
We denote the $\ell$-adic Tate module of $A$ as $\rmT_\ell A = \lim_n A[\ell^n]$.
For each $n$, the torsion representations $\Gal_K \to \GL(A[\ell^n])$ are compatible and yield in the limit $\rho_A \colon \Gal_K \to \GL(\rmT_\ell A)$. \\
Let $T_b([\ell])$ denote the preimage tree of the multiplication by $\ell$ map with root $b$. For more details we refer to \cref{sec: background-1}. 
A branch of a complete rooted tree is defined as a sequence of connected vertices $(\beta_n)_{0\leq n}$ which give a geodesic path starting from the root. 
Given a branch $\beta = (\beta_n)_n$ of the tree $T_b([\ell])$ this means algebraically $\ell \beta_{n+1}= \beta_n$ for all $n \geq 1$ and $\beta_0 = b$. 
The absolute Galois group of $K$ acts naturally on the tree $T_b([\ell])$ giving rise to the arboreal Galois representation $\rho_b \colon \Gal_K \to \Aut(T_b([\ell])).$
By using the branch $\beta$ of $T_b([\ell])$, one can identify $T_b([\ell])$ with $T_0([\ell])$ and the Galois representation factors over $\rmT_\ell A \rtimes \GL(\rmT_\ell A) \subseteq \Aut(T_0([\ell]))$, see \cref{semi-direct product embeds in tree}.
The following theorem answers the question which rational points $b$ lead to an image of $\rho_b$ which is as large as possible.

 \begin{mainthm}[\cref{arborealrep open image characterization}]\label{main arboreal thm intro}
	Let $A$ be an abelian variety over a finitely generated field $K$ and $b \in A(K).$
 	Suppose  $\Gamma$ is a subgroup of  $\GL(\rmT_\ell A)$ such that the image of the torsion representation $\rho_A \colon \Gal_K \to \GL(\rmT_\ell A)$ is open inside $\Gamma$. 
 	The following are equivalent.
 	\begin{enumerate}[label=(\roman*)]
 		\item The arboreal Galois representation $\rho_{b} \colon \Gal_K \to \rmT_\ell A \rtimes \Gamma$ has an open image.
 		\item The subgroup generated by $b$ is Zariski dense inside $A$.
 		\item The forward orbit $\calO_{[\ell]}(b) = \{\ell^n b \mid n \geq 0\} $ is Zariski dense in $A$.
 	\end{enumerate}
 	In particular, if $A$ is a simple abelian variety, for example an elliptic curve, then the assumptions are met if and only if $b$ is a non-torsion point which happens if and only if the forward orbit is infinite.
 \end{mainthm}

 \begin{remark}
 	Silverman states in \cite[p.~1]{silverman-dynamics} that a principal goal of dynamics is to ``classify the points [in a set] according to the behaviour of their orbit''.
 	It is dynamically satisfying to obtain a criterion, see \cref{main arboreal thm intro}, about the openness of the arboreal representation attached to a point in terms of the forward orbit of the point.
 \end{remark}
 
 \begin{remark}\label{rem: mumford-tate in intro}
 	If the Mumford-Tate conjecture is true for $A$, we can take $\Gamma$ to be commensurable with an open subgroup of $\MT_A(\Q_\ell)$, where $\MT_A$ denotes the Mumford-Tate group of $A$.
 	On December 12, OpenAI announced a proof of the Mumford-Tate conjecture, see \cite{OAI-mumford-tate}.
	Serre's open image theorem \cite{serre-openimage}, an instance of the Mumford-Tate conjecture, implies that we can take $\Gamma$ as the full $\GL(\rmT_\ell A) \cong \GL_2(\Z_\ell)$ in the case of an elliptic curve without complex multiplication.
 \end{remark}
 
 \begin{remark}\label{rem: IMG}
 	If we take $\Gamma = \im(\rho_A)$, then $\rmT_\ell A \rtimes \Gamma$ equals the arithmetic iterated monodromy group (IMG), see \cref{defIMG} and \cref{IMGofAV}.
 	In arithmetic dynamics, the arithmetic IMG is the natural upper bound for the image and the image is expected to be as large as possible unless there are special and non-generic circumstances. 
 \end{remark}
 
	By varying the root of the tree, another interesting question to ask is which base points lead to a similar sized arboreal image.
	In \cref{classifying arboreal image varying base points}, we classify in terms of arithmetic properties when the arboreal images of two base points are commensurable up to conjugacy. 

	To tackle \cref{main arboreal thm intro}, we divide the question about openness in the torsion and the Kummer part. 
	We set $K_\infty \colonequals K(A[\ell^\infty])$.
	The action of the absolute Galois group on the $\ell$-adic Tate module of $A$ factors over $\Gal(K_\infty/K)$.
	The  arboreal Galois representation $\rho_{b}$ restricted to $\Gal_{K_{\infty}}$ agrees with the Kummer character which we denote as $\kappa_{b} \colonequals \rho_{b}|_{\Gal_{K_\infty}}$ and also call the Kummer part.
	We obtain the following commutative diagram with exact rows
\begin{align*}
	\begin{gathered}
		\xymatrix{ 
			1 \ar[r] & 
			\Gal_{K_{\infty}} \ar[d]^{\kappa_{b}} \ar[r]  & 
			\Gal_K \ar[d]^-{\rho_{b}} \ar[r]  & 
			\Gal(K_\infty/K) \ar[d]^-{\rho_A} \ar[r] & 
			1 \\
			1 \ar[r] &
			\rmT_\ell A \ar[r]	& 
			\rmT_\ell A \rtimes \Gamma
			\ar[r]  & 
			\Gamma \ar[r] & 
			1.
		}
	\end{gathered}  
\end{align*} 
	With the help of the diagram, the arboreal Galois representation $\rho_{b}$ has an open image if and only if the images of $\kappa_{b}$ and $\rho_A$ are open in $\rmT_\ell A$ respectively $\Gamma$.
	Per construction, the image of $\rho_A$ is open inside $\Gamma$. 
	Hence, the problem is reduced to investigating for which rational points the image of $\kappa_b$ is open.
	
	We like to highlight Ribet's paper \cite{ribet} for foundational work on Kummer theory of semiabelian varieties.
	Bertrand and Hindry, see \cite[Theorem 2]{bertrand}, \cite[Proposition 1, Appendix 2]{hindry} and \cite[Theorem 5.2]{betrandsummerschool}, investigated the image of the Kummer part and referred to Ribet's methods \cite{ribet} instead of giving a complete proof. 	
	One purpose of this paper is to provide a complete story from a dynamics perspective. 
	We extract from Ribet's ideas what we need in our setting to allow us to generalize \cref{main arboreal thm intro} to abelian varieties over finitely generated fields over $\Q$. 
	In the following theorem, we give a formal list of assumptions when you can control the image of the Kummer representation.

	\begin{mainthm}[\cref{T_ell B in T_ell A of finite index}] \label{image kummer character intro}
		Let $B$ be
		the connected component through the origin of the Zariski closure of the subgroup generated by $b$.
		We set $K_\infty =  K(A[\ell^\infty])$ and write the Kummer character as $\kappa_b = \rho_b|_{\Gal_{K_\infty}} \colon \Gal_{K_\infty} \to \rmT_\ell A$.
		Suppose the following assumptions hold.
		\begin{enumerate}[label=(\roman*)]
			\item \label{item-1} The cohomology group $\rmH^1(\Gal(K_\infty/K), \rmT_\ell A)$ is torsion.
			\item \label{item-2} The natural homomorphism
			$\End_K(A) \otimes \Z_\ell \to  \End_{\Gal_K}(\rmT_\ell A)$ is an isomorphism.
			\item \label{item-3} The rational Tate module $\rmV_\ell A$ is a semi-simple $\Gal_K$-module.
			\item \label{item-4} The canonical homomorphism $A(K) \otimes \Z_\ell \to \lim_n A(K)/\ell^n A(K)$ is injective.
		\end{enumerate}
		Then the image of $\kappa_b$ is of finite index in $\rmT_\ell B$.
	\end{mainthm}

	Assumptions \ref{item-1}-\ref{item-4} from \cref{T_ell B in T_ell A of finite index} are weaker than axioms $B_1$ to $B_4$ from \cite{ribet}. 
	Ribet's axioms concern all prime numbers $\ell$ simultaneously and, furthermore, $B_1$ (compare with \ref{item-2}), $B_2$ (compare with \ref{item-3}) and $B_3$ (compare with \ref{item-1}) are mod $\ell$-analogues of \ref{item-1}-\ref{item-3} dealing with $A[\ell]$ rather than $T_\ell(A)$ or $V_\ell(A)$.
	In \cite[Proposition A.9]{bays-hart-pillay}, Bays, Hart and Pillay prove a similar result as \cref{image kummer character intro}. Contrary to our \cref{image kummer character intro}, they only work over number fields, and secondly, their approach also like Ribet's approach is based on properties of the torsion $A[\ell]$. Therefore the axiomatic approach of \cref{image kummer character intro} is more general. Furthermore, the claim in \cite[Proposition A.9]{bays-hart-pillay} is in terms of torsion cosets and so to be literally the same as the claim of \cref{image kummer character intro} requires a (fairly straight forward) translation into our abelian subvariety $B \subseteq A$.

	In the case of an elliptic curve over a number field, the corresponding arboreal Galois representation has been studied.
	For instances, \cite{cerchia-rouse}, \cite{lombardo-tronto-effectivetkummer} and \cite{uniformbounds} give explicit uniform bounds on the index of the arboreal image.
	Jones and Rouse state in \cite{jones-rouse} explicit conditions when the arboreal Galois representation of an elliptic curve over a number field is surjective.
	In \cite{pajazitiperucca} and \cite{langtrotter} they give a formula for the image of the arboreal Galois representation on the finite levels which implies that for infinitely many primes $\ell$, the $\ell$-adic arboreal Galois representation is surjective.
	For more background about Kummer theory of abelian varieties over number fields, we refer to Lombardo's survey \cite{lombardosurvey}.

	\subsection*{Outline of paper}
	\cref{sec: background} provides a dynamical set-up	where we explain how the arboreal Galois representation attached to $(A,[\ell],b)$ factors over $\rmT_\ell A \rtimes \GL(\rmT_\ell A)$ and reduce the question about openness of the arboreal representation to openness of the Kummer character.
	Moreover, in \cref{sec: IMG} we calculate the arithmetic and geometric IMG for $[\ell] \colon A \to A$. 
	\cref{sec: proving main theorem-1} determines the image of the Kummer character and \cref{sec: proving main theorem-2} investigates
	which arithmetic properties determine the arboreal image up to finite index and conjugation. 
	In \cref{sec: proving main theorem-3} we verify that assumptions \ref{item-1} to \ref{item-4} of \cref{image kummer character intro} are fulfilled for abelian varieties over finitely generated fields. 

	\subsection*{AI disclosure}  
	No AI was used for creating or writing this paper.

	\subsection*{Acknowledgements} 
	I would like to thank my first PhD advisor Jakob Stix for insightful discussions, answering numerous questions, explaining background material in an elegant way, and guiding me through the writing process.
	I would like to warmly thank my second advisor Valentijn Karemaker for many structured, helpful meetings and explanations as well as feedback for my writing.
	Moreover, I am thankful to Valentijn Karemaker and Jakob Stix for suggesting this project.
	I further thank Benjamin Steklov for taking interest and constructive discussions for example around \cref{orbit dense}. 
	The author was funded by the Deutsche Forschungsgemeinschaft (DFG, German Research Foundation) TRR 326 \textit{Geometry and Arithmetic of Uniformized Structures}, project number 444845124.

	\subsection*{Notation}\label{sec: notation}
	Throughout the paper, let $K$ denote a field of characteristic $0$.
	We specify in the statements when adding the assumption that $K$ is finitely generated. 
	Choosing an algebraic closure $\overline{K}$ of $K$, we write the absolute Galois group of $K$ as $\Gal_K = \Gal(\overline{K}/K)$. \\
	Let  $A/K$ be an abelian variety of dimension $g$ and $b$ a $K$-rational point of $A$.
	We define $B$  
	as the connected component through the origin of the Zariski closure of the subgroup generated by $b$.
	We fix a prime $\ell$, and denote by $A[\ell^n]$ the $\overline{K}$-points of the kernel of the multiplication $[\ell^n] \colon A \to A$.
	Moreover, we  set $K_\infty \colonequals  K(A[\ell^\infty])$.
	We denote the $\ell$-adic Tate module as $\rmT_\ell A = \lim_n A[\ell^n]$ and the rational Tate module as $\rmV_\ell A = \rmT_\ell A \otimes \Q_\ell$.
	The Galois action on the Tate module is written as $\rho_A \colon \Gal_K \to \GL(\rmT_\ell A)$.\\
	In the paper, $0$ is included in the natural numbers $\N$.
	For a set $X$ and a map $\varphi \colon X \to X$, we denote the forward orbit of a point $x \in X$ as 
	$ \calO_{\varphi}(x) = \{ \varphi^n(x) \mid n \in \N \}.	$

\section{Background} \label{sec: background}

\subsection{Arboreal Galois representations} \label{sec: background-1}

Let $d \geq 1$ be a natural number. 
A \textbf{complete rooted $d$-ary tree} $T$ is a rooted tree with $d^n$ vertices at level $n$, where level $n$ denotes all the vertices with distance $n$ to the root (each edge has length one), and each vertex at level $n$ is connected to $d$ vertices at level $n+1$.
Here is a sketch of a complete rooted $3$-ary tree up until level $2$:
\begin{center}
	\begin{tikzpicture}[
		grow=up,
		level distance={2*\ts*1cm},
		level 1/.style={sibling distance={7*\ts*1cm}},
		level 2/.style={sibling distance={2*\ts*1cm}},
		level 3/.style={sibling distance={0.8*\ts*1cm},
			level distance={1.2*\ts*1cm},
			edge from parent/.style={draw, dotted, thick}},
		vertex/.style={circle, fill, inner sep=1.5pt},
		edge from parent/.style={draw}
		]
		
		\node[vertex] {}
		child { node[vertex] {}
			child { node[vertex] {} \dotsup }
			child { node[vertex] {} \dotsup }
			child { node[vertex] {} \dotsup }
		}
		child { node[vertex] {}
			child { node[vertex] {} \dotsup }
			child { node[vertex] {} \dotsup }
			child { node[vertex] {} \dotsup }
		}
		child { node[vertex] {}
			child { node[vertex] {} \dotsup }
			child { node[vertex] {} \dotsup }
			child { node[vertex] {} \dotsup }
		};
	\end{tikzpicture}
\end{center}
A morphism between rooted trees is an injective morphism of trees that sends the root to the root.
Hence, the vertices at level $n$ are mapped to vertices at level $n$. 
An automorphism of $T$ in the sense of graphs automatically preserves the root as the only vertex of minimal valence and thus is an automorphism of rooted trees in the above sense.
Let us denote the tree $T$ until (including) level $n$ as $T_n$, then we can understand the automorphism group of the tree as a profinite group via $\Aut(T) = \lim_n \Aut(T_n)$ where the maps $\Aut(T_{n+1}) \to \Aut(T_n)$ are the well-defined restriction maps.  \\
We define a \textbf{branch} of a complete rooted tree as a sequence of connected vertices $(\beta_n)_{0\leq n}$ providing a geodesic path which starts from the root. 
Let us write the \textbf{set of all branches} as $\widehat{T}$ and the $n$-th level of $T$ as $T[n]$.
We take a look at the $1$-ary tree of the natural numbers $\N$, where we connect $n$ with $n+1$. 
We can describe the branches as
\[
\widehat{T}
= \Hom_{\text{rt}}(\N, T)
= \lim_{n} T[n],
\] 
where the morphism are taken in the category of rooted trees and the transition maps of the limit are given by sending a vertex at level $n+1$ to the vertex at level $n$ to which it is connected.

\begin{definition}
	\hfill
	\begin{enumerate}
		\item Let $G$ be a profinite group.  
		An \textbf{arboreal representation} of $G$ is a continuous homomorphism $G \to \Aut(T)$ where $T$ is a complete rooted $d$-ary tree.
		\item Given a field $K$, an \textbf{arboreal Galois representation} is an arboreal representation of $\Gal_K$.
	\end{enumerate}
\end{definition}

Let $f \colon A \to A$ be a finite  \'etale morphism and $b$ a $K$-rational point of $A$.
For a natural number $n$, we write $f^n$ for the $n$-th iterate of $f$.
We construct a complete $\deg(f)$-ary tree with root $b$ and denote it as $T_b(f)$.
The vertices at level $n$ consist of $f^{-(n)}(b)(\overline{K})$ and we connect $x \in f^{-(n+1)}(b)(\overline{K})$ with  $f(x) \in f^{-n}(b)(\overline{K})$.
The absolute Galois group acts naturally on the tree $T_b(f)$ and we obtain an arboreal Galois representation $\Gal_K \to \Aut(T_b(f)).$
Fixing a prime $\ell$ and considering for $f = [\ell] \colon A \to A$ the multiplication by $\ell$ map, we want to study the arboreal Galois action on the $\ell^{2g}$-ary tree $T_b([\ell])$. 
We note that $\rmT_\ell A$ acts simply transitively on the set of branches of $T_b([\ell])$.

\begin{lemma}\label{semi-direct product embeds in tree}
	\hfill
	\begin{enumerate}[label= (\alph*)]	
		\item  \label{item: embedding}
		The semi-direct product $\rmT_\ell A \rtimes \GL(\rmT_\ell A)$ embeds into $\Aut(T_0([\ell]))$.
		
		\item \label{item: bijection trees} 
		A branch $\beta$ of $T_b([\ell])$ yields a bijection of rooted trees $+ \beta \colon T_0([\ell]) \to T_b([\ell])$ where the inverse is given as $- \beta \colon T_b([\ell]) \to T_0([\ell]).$
		
		\item \label{item: factorization} 
		Let $\beta$ be a branch of $T_b([\ell]).$
		After identifying $T_0([\ell])$ with $T_b([\ell])$ as in \ref{item: bijection trees}, the arboreal Galois representation $\rho_	b$ on the tree $T_b([\ell])$ factors as
	\begin{align*}
		\rho_{b, \beta} \colon \Gal_K &
		\longrightarrow \rmT_\ell A \rtimes \GL(\rmT_\ell A) \\ 
		\sigma & 
		\longmapsto \bigl(\sigma(\beta) - \beta, \rho_A(\sigma)\bigr).
	\end{align*}
	
		\item \label{item: defined up to conjugation} Let $\beta$, $\beta' \in \widehat{T}_b([\ell])$.
		Then the arboreal representations $\rho_{b, \beta}$ and $\rho_{b, \beta'}$ are conjugate by an element of $\rmT_\ell A$.
\end{enumerate}
\end{lemma} 

\begin{proof}
	We set $f = [\ell]$.
	An embedding of the semi-direct product is given by
	\begin{align*}
		\rmT_\ell A \rtimes \GL(\rmT_\ell A) 
		& \hookrightarrow \Aut(T_0(f)) \\
		(x=(x_n)_n,M) 
		& \mapsto \big[ (\gamma_n)_n \mapsto \bigl( (M \bmod \ell^n)\gamma_n +x_n \bigr)_n \big],
	\end{align*}
	where the automorphism on the tree $T_0(f)$ is described on a branch $\gamma = (\gamma_n)_n$ with $\gamma_n \in A[\ell^n]$.\\
	Statement \ref{item: bijection trees} is an easy calculation.
 	Using \ref{item: embedding} and \ref{item: bijection trees}, we obtain the embedding 
	\begin{equation}\label{eq: compare trees}
		\rmT_\ell A \rtimes \GL(\rmT_\ell A) 
		\hookrightarrow \Aut(T_0(f))  
		\xrightarrow{(+\beta) \circ (-) \circ (-\beta)} \Aut(T_b(f)).
	\end{equation}
 	Next, we check that $\Gal_K \xrightarrow{\rho_{b, \beta}} \rmT_\ell A \rtimes \GL(\rmT_\ell A) \hookrightarrow \Aut(T_b(f))$ agrees with the natural Galois action on the tree.
	We calculate 
	\[
	\begin{alignedat}{2}
		\Gal_K &\to  \rmT_\ell A \rtimes \GL(\rmT_\ell A) 
		&&\hookrightarrow \Aut(T_0(f)) \\
		\sigma &\mapsto 
		(\sigma(\beta)-\beta, \rho_A(\sigma)) 
		&& \mapsto \big[ \gamma \mapsto \sigma(\gamma) + \sigma(\beta) - \beta \big].
	\end{alignedat}
	\]
	Using the identifications of \eqref{eq: compare trees}, this translate into the arboreal Galois representation on $T_b(f).$	\\
	To show \ref{item: defined up to conjugation}, let $\beta$, $\beta' \in \widehat{T}_b([\ell])$. 
	Their difference is an element in $\widehat{T}_0([\ell]) = \rmT_\ell A$ i.e. there exists $\gamma \in \rmT_\ell A$ such that $\beta = \beta' + \gamma$.
	For $\sigma \in \Gal_K$, we calculate inside the semi-direct product
	\begin{align*}
		\rho_{b, \beta}(\sigma) 
		&=  (\sigma(\beta) -\beta, \rho_A(\sigma)) \\
		&=  (\sigma(\beta' + \gamma) -\beta' - \gamma, \rho_A(\sigma)) \\
		&=  (-\gamma, 1)(\sigma(\beta') -\beta, \rho_A(\sigma))(\gamma,1) \\
		&= (\gamma,1)^{-1} \rho_{b,\beta'}(\sigma) (\gamma,1).	
	\end{align*} 
	Hence, $\rho_{b, \beta}$ and $\rho_{b, \beta'}$ are conjugate by $\gamma \in \rmT_\ell A$.
\end{proof}

\begin{remark}
	The natural Galois representation on the tree $T_b([\ell])$ does not depend on a branch.
	To be able to take full advantage of  the arithmetic properties, we want to work with a factorization over $\rmT_\ell A \rtimes \GL(\rmT_\ell A)$. 
	Meaning we need to switch from the fibres over $b$ to the fibres over $0$ i.e. we need to geometrically choose path between $b$ and $0$ which algebraically means choosing a branch of $T_b([\ell])$.
	Without fixing a branch of $T_b([\ell])$, the arboreal representation in form of a homomorphism $\Gal_K \to \rmT_\ell A \rtimes \GL(\rmT_\ell A)$ is only well defined up to conjugation by an element of $\rmT_\ell A$ and hence, strictly speaking a conjugacy class of representations.
	Since the focus of this paper deals with openness of the image of the arboreal representation, it is not crucial which explicit branch was fixed and we write the representation as 
	\[
	\rho_b \colon \Gal_K\to \rmT_\ell A \rtimes \GL(\rmT_\ell A).
	\]
	In \cref{sec: proving main theorem-2} however, it is helpful to fix branches, and we will work with $\rho_{b,\beta}$.
\end{remark}

\subsection{Reduction to the Kummer part}\label{sec: kummer part}

For every $n$, we have the short exact sequence 
\[0 \to A[\ell^n] \to A \xrightarrow{\ell^n \cdot}  A \to 0.
\]
We obtain a long exact cohomology sequence which starts as
\[ 0 \to A[\ell^n](K) \to A(K) \xrightarrow{\ell^n \cdot} A(K) \xrightarrow{\delta} \rmH^1(K, A[\ell^n]).
\]
Additionally, we note that the boundary map  $\delta$ factors as
\[A(K) \to A(K)/\ell^n A(K) \hookrightarrow \rmH^1(K, A[\ell^n]).\]
Taking the limit over all $n$, we obtain
\begin{equation}\label{eq: kummer injective}
A(K) 
\to \lim_n A(K)/\ell^n A(K) 
\hookrightarrow \lim_n \rmH^1(K, A[\ell^n])
\cong \rmH^1(K, \rmT_\ell A).
\end{equation}
The boundary morphism $\delta \colon A(K) \to \rmH^1(K, \rmT_\ell A)$ is called the \textbf{Kummer map}.
Let $\beta = (\beta_n)_n$ be a branch of $T_b([\ell])$.
The class $\delta(b)$ is represented as the \textbf{Kummer cocycle} $[\sigma \mapsto \sigma(\beta)-\beta]$.
Restricted to $K_\infty$, the Kummer cocycle becomes a homomorphism $\kappa_b \colon \Gal_{K_{\infty}} \to \rmT_\ell A$ which is called the \textbf{Kummer character}, and is independent of the choice of $\beta$.
Due to \cref{semi-direct product embeds in tree}, we obtain the following commutative diagram:
\begin{align*}
	\begin{gathered}
		\xymatrix{ 
			1 \ar[r] & \Gal_{K_{\infty}}  \ar[r] \ar[d]^{\kappa_b} & \Gal_K \ar[d]^-{\rho_{b}} \ar[r]  & \Gal(K_\infty/K) \ar[d]^-{\rho_A} \ar[r] & 1 \\
			1 \ar[r]& \rmT_\ell A \ar[r]	& \rmT_\ell A \rtimes \Gamma
			\ar[r]  & \Gamma \ar[r] & 1.
		}
	\end{gathered}  
\end{align*}

\begin{remark}\label{rem: mumford-tate conjecture}
The investigation of the image of the torsion representation $\rho_A \colon \Gal_K \to \GL(\rmT_\ell A)$ led to the Mumford-Tate conjecture and gave rise to a whole research area. \\
We fix an embedding $\sigma \colon \overline{K} \hookrightarrow \C$.
The first Betti-cohomology $\rmH^1_B(A_{\sigma},\Q)$ carries a $\Q$-Hodge structure.
The \textbf{ Mumford-Tate group} $\MT = \MT_A$ of $A$ is defined as the Mumford-Tate group of the Hodge structure $\rmH^1_B(A_{\sigma},\Q)$, see for example \cite[Definition 2.1.2 ]{moonen-mtc-survey}.
Using \cite[Theorem 2.11, Proposition 2.9]{hodgecycles}, we can replace $K$ by a finite extension, such that the Galois action on the $\ell$-adic Tate module factors over $\MT(\Q_\ell)$, 
see for instance \cite[§ 2.4.1]{kisin-mocz}.
The Mumford-Tate conjecture, stated in \cite{mumford-families}, predicts that the image of $\rho_A \colon \Gal_{K} \to \MT(\Q_\ell)$ is open inside $\MT(\Q_\ell)$.
On December 12, OpenAI released a proof of the Mumford-Tate conjecture, see \cite{OAI-mumford-tate}. \\
One of the earliest cases in which the Mumford–Tate conjecture was established is that of abelian varieties of CM type over number fields, see \cite{pohlmann}.
In the case when $A$ is an elliptic curve without CM, the Mumford-Tate group is isomorphic to the full $\GL_2/\Q$ and Serre's open image theorem \cite{serre-openimage} implies that the Mumford-Tate conjecture holds. 
Showing that the Mumford-Tate conjecture holds for elliptic curves with CM over number fields was known before, see \cite[Chapter IV, §2.2, theorem on page IV-11]{serre-ladic}. 
Absolutely simple abelian varieties of prime dimension over finitely generated fields over $\Q$ fulfil the Mumford-Tate conjecture, as stated in \cite{lombardo-nonsimple} which relies on \cite{ribet-hodge}, \cite{tankeev} and \cite{chi}. \\
Moreover, if $\MT=\GSp_{2g}$ and $g < 10^6$, the Mumford-Tate conjectures was known to be true for all but $82$ values of $g$, which is a consequence of \cite[Theorem 5.14]{pinkmtconj}.
For more known results about the Mumford-Tate conjecture, we refer to Section 2.4 of \cite{lombardo-nonsimple} or Section 4 of \cite{mtcimpliessatotate}. 
Details of the Mumford-Tate group and conjecture can be found in the survey paper \cite{moonen-mtc-survey}.
\end{remark}

Suppose $\Gamma$ is a subgroup of $\GL(\rmT_\ell A)$ such that the image of $\rho_A \colon \Gal_K \to \GL(\rmT_\ell A)$ has finite index in $\Gamma$. For instance, set $\Gamma$ to be the image of $\rho_A$.
Alternatively, up to a finite extension of $K$, one can take $\Gamma$ as the intersection of $\MT_A(\Q_\ell) \cap \GL(\rmT_\ell A)$ in $\GL(\rmV_\ell A)$, see
\cref{rem: mumford-tate conjecture}.

Recall that the goal is to explore for which $K$-rational points $b$ the image of the arboreal representation $\rho_{b}\colon \Gal_K \to \rmT_\ell A \rtimes \Gamma$ is open.
\cref{arboreal open iff kummer open} reduces the study to determining the rational points for which the Kummer character has open image. 
The missing ingredient to prove \cref{arboreal open iff kummer open} is the following lemma.

 \begin{lemma}\label{snake lemma for non abelian groups}
	Let $G$, $G'$, $G''$, $H$, $H'$, $H''$ be groups.
	Given group homomorphisms with exact rows as follows
	\begin{align*}
		\begin{gathered}
			\xymatrix{ 
				1 \ar[r] &
				G' \ar[r] \ar[d]^{\gamma'} & 
				G \ar[r] \ar[d]^{\gamma}  &
				G'' \ar[r] \ar@{^{(}->}[d]^{\gamma''} & 
				1 \\
				1 \ar[r] &
				H' \ar[r] &
				H \ar[r] &
				H'' \ar[r] &
				1. 
			}
		\end{gathered}  
	\end{align*} 	
	Then the sets $H'/\im(\gamma')$ and $H''/\im(\gamma'')$ are finite if and only if the set $H/\im(\gamma)$ is finite. 
\end{lemma}

\begin{proof}	
	One can use the ideas of the Snake lemma in the non-abelian setting since the induced map $H/\gamma(G) \twoheadrightarrow H''/\gamma''(G'')$ is surjective with $H'$ acting transitive on the fibres.
\end{proof}

\begin{proposition}\label{arboreal open iff kummer open}
	Suppose $b \in A(K)$ and let $\Gamma \in \GL(\rmT_\ell A)$ be such that the image of $\Gal_K \to \GL(\rmT_\ell A)$ is open inside $\Gamma$.
	We denote $K_\infty = K(A[\ell^\infty])$.
	The arboreal representation $\rho_{b} \colon \Gal_K\to \rmT_\ell A \rtimes \Gamma$ has an open image if and only if
	the Kummer character $\kappa_{b} \colon \Gal_{K_{\infty}} \to \rmT_\ell A$ has an open image.
\end{proposition}

\begin{proof}
	The group homomorphism $\rho_{b}$ is a continuous, closed map between profinite groups.
	Therefore, the arboreal Galois representation $\rho_{b}$ has an open image if and only if its image is of finite index in the semidirect product $\rmT_\ell A \rtimes \Gamma$.
	Applying \cref{snake lemma for non abelian groups} to the diagram
	\begin{align*}
		\begin{gathered}
			\xymatrix{ 
				1 \ar[r] & \Gal_{K_{\infty}} \ar[d]^{\kappa_{b}} \ar[r]   & \Gal_K \ar[d]^-{\rho_{b}} \ar[r]  & \Gal(K_\infty/K) \ar[d]^-{\rho_A} \ar[r] & 1 \\
				1 \ar[r]& \rmT_\ell A \ar[r]	& \rmT_\ell A \rtimes \Gamma
				\ar[r]  & \Gamma \ar[r] & 1,
			} 
		\end{gathered}  
	\end{align*} 
	yields the statement.
\end{proof}

\subsection{Arithmetic and geometric iterated monodromy groups}\label{sec: IMG}

Let $X/K$ be a connected scheme, $f \colon X \to X$ a finite  \'etale morphism and  $\overline{x} \colon \Spec(\overline{K}) \to X$ a geometric point.
We take a look at the  \'etale fundamental group of $X$, denoted as $\pi_1^{\et}(X,\overline{x}) = \pi_1(X, \overline{x})$, which classifies finite  \'etale coverings of $X$.
Given a finite  \'etale covering $g \colon Y \to X$, the $\overline{K}$-points of the fibre $g^{-1}(\overline{x})$ inherit a natural $\pi_1(X,\overline{x})$ action. The functor from the category of finite  \'etale coverings to the category of finite sets with a $\pi_1(X,\overline{x})$ action is an equivalence of categories.  \\
Since $f \colon X \to X$ is finite  \'etale, so is every iterate of $f$ and the  \'etale fundamental group acts naturally on the tree $T_{\overline{x}}(f)$ resulting in an arboreal representation $\rho_f \colon \pi_1(X, \overline{x}) \to \Aut(T_{\overline{x}}(f)).$

\begin{definition}\label{defIMG}
	Let $X/K$ be a connected scheme with 
	a geometric point $\overline{x} \in X(\overline{K})$.
	Assume $f \colon X \to X$ is finite  \'etale. 
	\begin{enumerate}
		\item The image of $\pi_1(X,\overline{x}) \to \Aut(T_{\overline{x}}(f))$ is called the \textbf{arithmetic iterated monodromy group (IMG)} and denoted as $\gari$. 

		\item The \textbf{geometric IMG}, written as $\ggeo$, is the image
		\[
		\pi_1(X_{\overline{K}}, \overline{x}) \hookrightarrow \pi_1(X,\overline{x}) \to \Aut(T_{\overline{x}}(f)).
		\]
	\end{enumerate}
	The definition of the arithmetic and geometric IMG is independent of the base point. 
	Let $\overline{x}$, $\overline{y} \in X(\overline{K}).$
	Choosing an \'etale path from $\overline{x}$ to $\overline{y}$, yields an isomorphism between $T_{\overline{x}}(f)$ and $T_{\overline{y}}(f)$ that maps the arithmetic and geometric IMG defined over $\overline{x}$ to the arithmetic and respectively geometric IMG defined over $\overline{y}$.
\end{definition}

\begin{remark}
	We have a natural embedding $\ggeo \subseteq \gari$.
\end{remark}

\begin{remark}
	Suppose we have $x \in X(K)$ and a geometric point $\overline{x}$ above $x$.
	Then the image of the arboreal Galois representation $\Gal_K \to \Aut(T_{\overline{x}}(f))$ is contained in the arithmetic IMG. \\	
	Indeed, the short exact sequence 
	\[1 \to \pi_1(X_{\overline{K}}, \overline{x}) \to \pi_1(X,\overline{x}) \to \Gal_K \to 1\]
	splits and we write the section induced by $x$ as $s_x$.
	The composition $\Gal_K \xrightarrow{s_x} \pi_1(X, \overline{x}) \to \Aut(T_{\overline{x}}(f))$
	is equal to the arboreal Galois representation attached to $(X,f,x)$.
	Hence, the image of the arboreal representation is contained in $\gari$, providing an upper bound.
\end{remark}

The theory of iterated monodromy groups goes back to \cite{self-similar}. 
The arithmetic and geometric IMG are of central interest when studying the dynamics of rational functions, see for example 
\cite{pink-img-inf},
\cite{pink-img}, 
\cite{question-iter-gal},
\cite{fin-index-unicritical},
\cite{adams-hyde},
\cite{specializations},
\cite{han-tucker-fin-index-unicritical},
\cite{img-deg3}.
One guiding principle is that the image of the arboreal Galois representation is as large as possible, i.e. having finite index in the arithmetic IMG if we are not in a special case. 
The following proposition determines the arithmetic and geometric IMG for an abelian variety with the multiplication by a prime map and explains the relation to our main theorem.

\begin{proposition}\label{IMGofAV}
	Let $A/K$ be an abelian variety and $\ell$ a prime.
	The geometric IMG of $[\ell] \colon A\to A$ 
	is isomorphic to $\rmT_\ell A$ and the arithmetic IMG is isomorphic to $\rmT_\ell A \rtimes \im(\rho_A \colon  \Gal_K \to \GL(\rmT_\ell A))$.	
\end{proposition}
\begin{proof}
	For a natural number $n$, the map $[n] \colon A_{\overline{K}} \to A_{\overline{K}}$ is a finite  \'etale cover with Galois group isomorphic to $A[n]$, given via translation.
	Hence, we have a surjection $\pi_1(A_{\overline{K}},0) \twoheadrightarrow  A[n].$
	Moreover, the system of all $[n] \colon A_{\overline{K}}\to A_{\overline{K}}$ is cofinal among all connected finite \'etale covers of $A_{\overline{K}}$, and we obtain an isomorphism
	\[ 
	\pi_1(A_{\overline{K}},0) 
	\xrightarrow{\cong} \lim_n A[n] 
	= \prod_{p \text{ prime}} \rmT_p(A).
	\]
	The geometric  \'etale fundamental group $\pi_1(A_{\overline{K}},0)$ acts as $\rmT_\ell A$ by addition on $T_0([\ell])$, meaning we have 
	$\ggeo  \cong \rmT_\ell A $.
	The rational point $0$ leads to a splitting 
	$s_0 \colon \Gal_K \to \pi_1(A, 0)$ which yields the description 
	\[
	\pi_1(A,0) = \pi_1(A_{\overline{K}},0) \rtimes s_0(\Gal_K).
	\]
	The composition 
	$\Gal_K \xrightarrow{s_0} \pi_1(A,0) \xrightarrow{\rho_{[\ell]}} \Aut(T_0([\ell]))$ equals the arboreal Galois representation from \cref{semi-direct product embeds in tree}
	\[
	\Gal_K \xrightarrow{\rho_{0}} \rmT_\ell A \rtimes \GL(\rmT_\ell A) \to \Aut(T_0([\ell])).
	\]
	By choosing the branch consisting of $0$ on each level, \cref{semi-direct product embeds in tree} tells us that the image of $\rho_0$ equals the image of $\rho_A \colon \Gal_K \to \GL(\rmT_\ell A)$.
	Therefore, $\gari$ is generated by 
	\[ 
	\left\langle \ggeo, \rho_{[\ell]}(s_0(\Gal_K))\right\rangle \subseteq \Aut(T_0([\ell])).
	\]
	And consequently,
	\[
	\gari 
	= \ggeo \rtimes \rho_{[\ell]}(s_0(\Gal_K))
	= \ggeo \rtimes \rho_A(\Gal_K)
	= \rmT_\ell A \rtimes \rho_A(\Gal_K).
	\qedhere
	\] 
\end{proof}

\section{Proving the main theorem}\label{sec: proving main theorem}

\subsection{Kummer theory}\label{sec: proving main theorem-1}

The main ingredient to investigate which rational points have an open image of their Kummer character is \cref{T_ell B in T_ell A of finite index}. 
Afterwards, we verify that the assumptions of the theorem are fulfilled for finitely generated fields over $\Q$.
Then, we are left to relate $\rmT_\ell B \subseteq \rmT_\ell A$ being of finite index to the Zariski closure of the forward orbit, see \cref{orbit dense}. \\
Suppose $b$ is a $K$-rational point, and we set $B$ for the connected component through the origin of the Zariski closure of the subgroup generated by $b$.
We recall that $K_\infty $ is defined as $K(A[\ell^\infty])$ and the arboreal Galois representation is denoted by $\rho_b \colon \Gal_K \to \rmT_\ell A \rtimes \GL(\rmT_\ell A)$.

\begin{proposition}\label{kummer factors over T_ell B}
	The Kummer character $\kappa_b  \colon \Gal_{K_\infty} \to \rmT_\ell A$
	\begin{enumerate}[label= (\alph*)]
		\item \label{item: Kummer factorization} factors over $\rmT_\ell B$, and
		\item \label{item: Kummer submodule} its image is a $\Gal_K$-submodule of $\rmT_\ell B$.
	\end{enumerate}
\end{proposition}

\begin{proof}
	To show \ref{item: Kummer factorization}, we set $C$ as the quotient $A/B$. 
	By definition, the sequence $0 \to B \to A \to C \to 0$ is exact.
	Moreover, by applying the Tate module, the sequence 
	$0 \to  \rmT_\ell B \to \rmT_\ell A \to \rmT_\ell C \to 0$ stays exact. 
	The absolute Galois group of $K_\infty$ acts trivially on $\rmT_\ell A$, 
	which implies that the homomorphism $\rmH^0(K_\infty, \rmT_\ell A)  \to \rmH^0(K_\infty, \rmT_\ell C) $ is surjective. 
	Therefore, $\rmH^1(K_\infty, \rmT_\ell B) \to \rmH^1(K_\infty, \rmT_\ell A)$ is injective.	
	We obtain the following diagram with exact rows
	\begin{align*}
		\begin{gathered}
			\xymatrix{ 
				0 \ar[r] &
				B(K) \ar[r] \ar[d] & 
				A(K) \ar[d] \ar[r] &
				C(K) \ar[d] \\
				0 \ar[r] &
				\rmH^1(K_\infty, \rmT_\ell B) \ar[r] & 
				\rmH^1(K_\infty, \rmT_\ell A) \ar[r] & 
				\rmH^1(K_\infty, \rmT_\ell C),
			}
		\end{gathered}  
	\end{align*}
	where the columns are the maps sending a rational point to its corresponding Kummer character.
	We observe that the $\Z_\ell$-modules in the bottom row are torsion free.
	The group $B$ has finite index in the Zariski closure of the subgroup generated by $b$, meaning that we find a natural number $N >0$ such that $Nb \in B(K).$
	Then, the map $\kappa_{Nb}$ factors over $\rmT_\ell B$, and hence its image in $\rmH^1(K_\infty, \rmT_\ell C)$ vanishes. 
	Given that $N \cdot \kappa_b = \kappa_{Nb}$, the image of $\kappa_b$ in $\rmH^1(K_\infty, \rmT_\ell C)$ will be annihilated by $N$.
	Therefore, the image of $\kappa_b$ is torsion, but $\rmH^1(K_\infty, \rmT_\ell C)$ is torsion free, so $\im(\kappa_b)$ equals $0$.
	
	For \ref{item: Kummer submodule}, we note that the action of $\GL(\rmT_\ell A)$ on $\rmT_\ell A$ can be computed  after choosing a preimage as conjugation in the semi-direct product $\rmT_\ell A \rtimes \GL(\rmT_\ell A)$. In other words, given $\alpha \in \rmT_\ell A$, and $M \in \GL(\rmT_\ell A)$ with $(\gamma, M) \in \rmT_\ell A \rtimes \GL(\rmT_\ell A)$, we can compute the action  as $M\alpha = (\gamma, M) (\alpha,1) (\gamma,M)^{-1}$.
	Consequently, for $x \in \Gal_{K_{\infty}}$ and $\sigma \in \Gal_K$, we get
	\[
	\sigma.\kappa_b(x) 
	= \rho_b(\sigma) \rho_b(x) \rho_b(\sigma)^{-1}
	= \rho_b(\sigma x \sigma^{-1})
	= \kappa_b(\sigma x \sigma^{-1}) \in \im(\kappa_b).
	\qedhere
	\] 
\end{proof}

\begin{lemma}\label{Delta injective}
	Suppose the following assumptions hold.
	\begin{enumerate}[label=(\alph*)]
		\item \label{ass: torsion-1} The cohomology group $\rmH^1(\Gal(K_\infty/K), \rmT_\ell A)$ is torsion.
		\item \label{ass: inj-1} The canonical homomorphism $A(K) \otimes \Z_\ell \to \lim_n A(K)/\ell^n A(K)$ is injective.
	\end{enumerate}
	Then the homomorphism induced by the Kummer map 
	\[
	\Delta \colon 	\Bigl(A(K)/A(K)_{\tors}\Bigr) \otimes \Z_{\ell} \to \rmH^1(K_{\infty}, T_{\ell}A)
	\]
	is injective.
\end{lemma}

\begin{proof}
	We first explain that $\Delta$ is well defined.
	Tensoring the exact sequence 
	\[
	0 
	\to A(K)_{\tors} 
	\to A(K) 
	\to A(K)/A(K)_{\tors}
	\to 0
	\]
	by $\Z_\ell$, the resulting sequence will stay exact. 
	In the following diagram 
	\begin{align*}
		\begin{gathered}
			\xymatrixcolsep{1pc}\xymatrixrowsep{1pc}
			\xymatrix{ 
				0 \ar[r] 
				& A(K)_{\tors} \otimes \Z_{\ell} \ar[r] \ar[dd] &
				A(K) \otimes \Z_{\ell}  \ar[r] \ar@{^{(}->}[d]^{\ref{ass: inj-1}}&
				\Bigl(A(K)/A(K)_{\tors}\Bigr) \otimes \Z_{\ell} \ar[dd]^{\Delta} \ar[r]& 0\\
				& & 
				\lim_n A(K)/\ell^n A(K) \ar@{^{(}->}[d] & \\
				0 \ar[r] & 
				\rmH^1(\Gal(K_{\infty}/K),T_{\ell} A) \ar[r]^-{\inf} & 
				\rmH^1(K, T_{\ell} A) \ar[r]^-{\res} &
				\rmH^1(K_{\infty}, T_{\ell}A), & 	 				
			}
		\end{gathered}  
	\end{align*}
	the bottom row equals the inflation-restriction sequence, which is exact.
	The vertical map in the middle is induced by the Kummer map.
	The composition 
	\[
	A(K)_{\tors} 
	\subseteq A(K) 
	\to \rmH^1(K, \rmT_\ell A) 
	\xrightarrow{\res}  \rmH^1(K_\infty,\rmT_\ell A)
	\]
	equals the zero maps since the target is torsion free.
	This defines a unique map $\Delta$ as in the diagram and also the vertical map on the left is well defined.
	Assumption \ref{ass: inj-1} together with \eqref{eq: kummer injective} shows that the middle vertical arrow is injective.
	Using the snake lemma, we get
	\[
	0 
	\to \ker(\Delta) 
	\to \rmH^1(\Gal(K_{\infty}/K),T_{\ell} A)/ (A(K)_{\tors} \otimes \Z_\ell).
	\]
	Adding \ref{ass: torsion-1} implies that the kernel of $\Delta$ is torsion but $(A(K) /A(K)_{\tors}) \otimes \Z_\ell$ is torsion free.
\end{proof}

\begin{theorem}\label{T_ell B in T_ell A of finite index}
	Let $A/K$ be an abelian variety, $b \in A(K)$ a rational point, and $B$ be the connected component of the Zariski closure of the subgroup generated by $b$.
	Suppose the following assumptions hold.
	\begin{enumerate}[label=(\roman*)]
			\item \label{ass: torsion} The cohomology group $\rmH^1(\Gal(K_\infty/K), \rmT_\ell A)$ is torsion.
			\item \label{ass: T_ell iso} The natural homomorphism
			$\End_K(A) \otimes \Z_\ell \to  \End_{\Gal_K}(\rmT_\ell A)$ is an isomorphism.
			\item \label{ass: semi-simple} The rational Tate module $\rmV_\ell A$ is a semi-simple $\Gal_K$-module.
			\item \label{ass: inj} The canonical homomorphism $A(K) \otimes \Z_\ell \to \lim_n A(K)/\ell^n A(K)$ is injective. 
	\end{enumerate}
	Then the image of the Kummer character $\kappa_b \colon \Gal_{K_\infty} \to \rmT_\ell A$ is of finite index in $\rmT_\ell B$.
\end{theorem}

\begin{proof}
	We set $M \colonequals \im(\kappa_b)$, which is a $\Gal_K$-submodule of $ \rmT_\ell B \subseteq \rmT_\ell A$ according to \cref{kummer factors over T_ell B}\ref{item: Kummer submodule}.
	If the dimension of $M \otimes \Q_\ell$ agrees with the dimension of $\rmV_\ell B$, then $(\rmT_\ell B/M) \otimes \Q_\ell = 0$, which is equivalent to $\rmT_\ell B/M$ being finite. 
	Assume
	$\dim_{\Q_{\ell}}(M \otimes \Q_\ell) < \dim_{\Q_{\ell}}(\rmV_\ell B)$. 
	We write $\Ann(b)$ for the kernel of the second map in
	\begin{align*}
		0 
		\to \Ann(b) 
		\to \End_K(A) 
		&\to A(K)/A(K)_{\tors} \\
		f & \mapsto f(b).
	\end{align*}
	The sequence stays exact after tensoring it with $\Z_\ell$.
	We obtain the following diagram with  $\Delta$ from \cref{Delta injective}
	\begin{align} \label{diagram T_ell}
		\begin{gathered}
			\xymatrix{ 
				0 \ar[r] &
				\Ann(b) \otimes \Z_\ell \ar[r] \ar[d] &
				\End_K(A) \otimes \Z_\ell \ar[d]^{T_\ell(-)}_\cong \ar[r]& 
				\left(A(K)/A(K)_{\tors}\right) \otimes \Z_\ell \ar[d]^{\Delta} \\ 
				0 \ar[r] &
				\ker((-) \circ \kappa_b) \ar[r] & 
				\End_{\Gal_K}(\rmT_\ell A) \ar[r]^{(-)\circ \kappa_b}& 
				\rmH^1(K_\infty, \rmT_\ell A).
			}
		\end{gathered}  
	\end{align}
	The right square commutes since given
	$f \in \End_K(A)$ and $\beta \in \widehat{T}_b([\ell]),$
	we can compute
	\[
	\Delta(f(b))
	= \kappa_{f(b)}
	= \left[\sigma \mapsto \sigma (f(\beta))- f(\beta) \right]
	= \rmT_\ell(f) \left[\sigma \mapsto (\sigma(\beta) -\beta) \right]
	= \rmT_\ell(f) \circ \kappa_b.
	\]
	Assumption \ref{ass: T_ell iso} states that the vertical, middle map is an isomorphism.
	Using \ref{ass: torsion} and \ref{ass: inj}, we showed in \cref{Delta injective} that the homomorphism $\Delta$ is injective.
	Applying the five lemma to diagram \eqref{diagram T_ell}, we conclude that the vertical homomorphism on the left is an isomorphism. 
	
	Since $\rmV_\ell A$ is semisimple by assumption \ref{ass: semi-simple}, also the submodule $\rmV_\ell B$ is semisimple.
	Therefore, there exists a $\Gal_K$-submodule $W$ such that 
	\[(M \otimes \Q_\ell) \oplus W = \rmV_\ell B.\]
	Additionally, there exists an projector $\varphi^0 \in \End_{\Gal_K}(\rmV_\ell A)$ onto $W$ as a direct summand of $\rmV_\ell A$, which implies that $\varphi^0|_{W} = \id_W$ and $\varphi^0(M \otimes \Q_\ell) = 0$.
	Choosing $m$ large enough yields an endomorphism $\varphi = \ell^m \varphi^0$ of $\rmT_\ell A$ which is trivial on $M$ and non-trivial on $W \cap \rmT_\ell A$. 
	To put it differently, $\varphi$ is mapped under $(-)\circ \kappa_b$ to $0$.
	Hence, it is contained in the kernel of the lower row of diagram \eqref{diagram T_ell}.
	Using the isomorphism on the left of diagram \eqref{diagram T_ell}, we get for every $n \in \N$ an element $f_n \in \Ann(b)$ and $\varphi_n \in \ker((-) \circ \kappa_b)$ such that 
	\[
	\varphi = f_n + \ell^n \varphi_n.
	\]
	Because $f_n(b) \in A(K)_{\tors}$, there exists a natural number $N \geq 1$ depending on $n$ such that $f_n(Nb)=0$.
	Given that $f_n$ is algebraic, the endomorphism also vanishes on the Zariski closure of $\langle Nb \rangle$.
	Since 
	\[
	\overline{\langle Nb \rangle}^{\Zar} \subseteq \overline{\langle b \rangle}^{\Zar}
	\]
	is of finite index, their connected component of the origin is equal.
	In particular, we obtain $f_n(B) = 0 $ for all $n \geq 0.$
	Moreover, we get $\rmT_\ell(f_n)(\rmT_\ell B)=0$ and $\varphi|_{\rmT_\ell B} = \ell^n \varphi_n|_{\rmT_\ell B}$.
	Using this argument for all $n$, we get $\varphi|_{\rmT_\ell B}$ is contained in the intersection 
	\[
	\bigcap_n \ell^n \End_{\Gal_K}(\rmT_\ell B) = 0,
	\]
	which vanishes since $\End_{\Gal_K}(\rmT_\ell B)$ is a free $\Z_\ell$-module.
	We recall the decomposition $\rmV_\ell B = (M \otimes \Q_\ell) \oplus W.$ 
	In particular, $\varphi$ restricted to $W\cap \rmT_\ell B$ vanishes.
	Now we reach a contradiction since we constructed $\varphi$ to be non-zero on $W\cap \rmT_\ell B$.
\end{proof}

\begin{remark}
	The same methods show that \cref{T_ell B in T_ell A of finite index} also holds for semiabelian varieties, in particular for tori.
	However, for a semiabelian variety that is a non-torsion extension of an abelian variety by a torus,
	property \ref{ass: semi-simple} will typically not hold.
\end{remark}

\begin{corollary}\label{point torsion iff kummer character vanishes}
	The point $b \in A(K)$ is torsion if and only if its Kummer character $\kappa_b \colon \Gal_{K_{\infty}} \to \rmT_\ell A$ vanishes.
\end{corollary}

\begin{proof}
	We recall that $B$ is the connected component of the Zariski closure of $\langle b \rangle$.
	In particular, $B$ is an abelian variety and $0 \subseteq B$ is of finite index if and only if $B$ vanishes.
	Thus, \cref{T_ell B in T_ell A of finite index} implies that the image of $\kappa_b$ vanishes if and only if $B$ vanishes which happens if and only if $b$ is a torsion point.
\end{proof}

\subsection{Description of the arboreal image}\label{sec: proving main theorem-2}

Let $b \in A(K)$ and $B$ be the connected component of the Zariski closure of the subgroup generated by $b$.
We set $\Gamma_A$ as the image of $\rho_A \colon \Gal_K \to \GL(\rmT_\ell A)$ and $K_{\infty,A} = K(A[\ell^\infty])$.
Denoting $C = A/B$, we write analogously $\Gamma_C= \im (\rho_C \colon \Gal_K \to \GL(\rmT_\ell C))$ and $K_{\infty,C} = K(C[\ell^\infty])$.
The $\ell$-adic torsion $A[\ell^\infty]$ surjects onto $C[\ell^\infty]$ resulting in the field inclusion $K_{\infty, C} \subseteq K_{\infty, A}$ which implies the surjective homomorphism
\[
\Gamma_A 
= \Gal(K_{\infty, A}/K) 
\twoheadrightarrow \Gal(K_{\infty, C}/K) 
= \Gamma_C.
\]
A rational point $c \in C(K)$ leads to a splitting $s_c$ of
\[
1 
\to \pi_1(C_{\overline{K}},c)
\to \pi_1(C,c)
\to \Gal_K
\to 1.
\]
The composition $\Gal_K \xrightarrow{s_c} \pi_1(C,c) \twoheadrightarrow \rmT_\ell C \rtimes \Gamma_C$ equals the arboreal Galois representation where the second map is the surjection onto the arithmetic IMG of $[\ell] \colon C \to C$, 
which we calculated in \cref{IMGofAV}. 
\cref{point torsion iff kummer character vanishes} tells us that the arboreal representation $\rho_c \colon \Gal_K \to \rmT_\ell C \rtimes \Gamma_C$ factors over $\Gamma_C$ if and only if $c$ is a torsion point. \\
Let $c \in C(K)$ be a torsion point. Using the diagram 
\begin{align} 
	\begin{gathered}
		\xymatrixcolsep{2pc}\xymatrixrowsep{1pc}
		\xymatrix{ 
			1 \ar[r] & 
			\Gal_{K_{\infty, C}} \ar[r] \ar[dd]^{\kappa_c=0} & 
			\Gal_K \ar[r] \ar[d]  &  
			\Gal(K_{\infty, C}/K) \ar[r] \ar@{=}[dd] & 
			1 \\
			& &
			\pi_1(C,c) \ar[d]
			& & \\
			1 \ar[r] &
			\rmT_\ell C\ar[r] &
			\rmT_\ell C \rtimes \Gamma_C  \ar[r] &
			\Gamma_C \ar[r] &
			1, 
		}
	\end{gathered}  
\end{align} 
we get a section $s_c \colon \Gamma_C \to \rmT_\ell C \rtimes \Gamma_C$ up to conjugation by an element in $\rmT_\ell C$.
We remark that $\rmT_\ell C$ equals the geometric IMG of $[\ell] \colon C \to C$ as shown in \cref{IMGofAV}.

\begin{definition}
	Let $G$ be a group and $H$, $H'$ subgroups of $G$.
	\begin{enumerate}
		\item The subgroup $H$ is \textbf{commensurable} with $H'$ if $H \cap H' \subseteq H$ and $H \cap H' \subseteq H'$ are of finite index.
		
		\item We say $H$ and $H'$ are \textbf{commensurable up to conjugacy} if $H$ is commensurable with a conjugate  of $H'$ inside $G$, i.e. there exists $g\in G$ such that $H$ and $gH'g^{-1}$ are commensurable.
	\end{enumerate}
\end{definition}

\begin{lemma} \label{classifying arboreal image lemma}
	Suppose $c,$ $c' \in C(K)$ are torsion points. 
	The following are equivalent.
	\begin{enumerate}[label=(\roman*)]
		\item \label{item: c=c'} We have $c= c' \in C(K)_{\tors} \otimes \Z_\ell.$ 
		
		\item \label{item: arboreal conjugated} The arboreal representations $\rho_c$, $\rho_{c'} \colon \Gal_K \to \rmT_\ell C \rtimes \Gamma_C$ are conjugated by an element in $\rmT_\ell C$.
		
		\item \label{item: image section commensurable} 
		The image of $s_c$ is commensurable up to conjugacy with the image of $s_{c'}$. 
	\end{enumerate}
\end{lemma}

\begin{proof}
	Using Kummer theory, see \cref{sec: kummer part}, statement \ref{item: c=c'} is equivalent to the Kummer classes $\delta(c)$, $\delta(c')$ being the same in $\rmH^1(K, \rmT_\ell C)$.
	Choosing branches $\gamma \in \widehat{T}_c([\ell])$ and $\gamma' \in \widehat{T}_{c'}([\ell])$, the corresponding cocycles are represented by
	\[
	\delta(c) = [\sigma \mapsto \sigma(\gamma) - \gamma], \quad
	\delta(c') = [\sigma \mapsto \sigma(\gamma') - \gamma'].
	\]
	Consequently, $\delta(c) = \delta(c')$ if and only if there exists a branch $\alpha \in \widehat{T}_0([\ell]) = \rmT_\ell C$ such that 
	\[
	(\sigma \mapsto (\sigma(\gamma') - \gamma')) 
	= (\sigma \mapsto (\sigma(\gamma) - \gamma)) + (\sigma \mapsto \sigma(\alpha)-\alpha))
	= (\sigma \mapsto \sigma(\gamma + \alpha) -(\gamma+ \alpha)).
	\]
	Using the branches $\gamma +\alpha \in \widehat{T}_c([\ell])$, $\gamma' \in \widehat{T}_{c'}([\ell])$ and \cref{semi-direct product embeds in tree}, shows the equality 
	$\rho_{c, \gamma +\alpha} = \rho_{c', \gamma'}$ as well as that $\rho_{c, \gamma +\alpha}$ and $\rho_{c,\gamma}$ are conjugated.
	To summarize, \ref{item: arboreal conjugated} is equivalent to \ref{item: c=c'}. \\
	\cref{point torsion iff kummer character vanishes} states that the Kummer characters $\kappa_c$ and $\kappa_{c'}$ vanish.
	Hence, $\rho_c$ and $\rho_{c'}$ factor over $s_c$ and $s_{c'}$, and \ref{item: arboreal conjugated} implies \ref{item: image section commensurable}. \\
	Assuming \ref{item: image section commensurable}, we find an open subgroup $H \subseteq \Gamma_C$ such that there is a conjugate of $s_c(H)$ which equals $s_{c'}(H)$.
	Galois theory tells us that there is a finite extension $L/K$ such that 
	\[
	s_c|_{\Gal_L} = s_{c'}|_{\Gal_L} \colon \Gal_L \to \rmT_\ell C \rtimes \Gal_L.
	\]
	Therefore, the arboreal representation $\rho_c|_{\Gal_L}, \rho_{c'}|_{\Gal_L} \colon \Gal_L \to \rmT_\ell C \rtimes \Gamma_C$ are the same.
	Using our knowledge that \ref{item: c=c'} is equivalent \ref{item: arboreal conjugated} over $L$, shows that $c = c' \in C(L)_{\tors} \otimes \Z_\ell$ which is equivalent to $c = c'$ in $C(K)_{\tors} \otimes \Z_\ell$. This concludes the proof since we showed that \ref{item: image section commensurable} implies \ref{item: c=c'}.
\end{proof}

In the following assume that $c$ is the image of $b$ under $p \colon A \to C =A/B$ and we write $p_{\ast} \colon \widehat{T}_b([\ell]) \to \widehat{T}_c([\ell]).$
The point $c$ is a torsion point and $\rho_c \colon \Gal_K \to \rmT_\ell C \rtimes \Gamma_C$ factors over $\Gamma_C$ and we obtain a section 
\[s_c \colon \Gamma_C \to \rmT_\ell C \rtimes \Gamma_C
\]
up to conjugation by an element of $\rmT_\ell C$.
Furthermore, the projection 
\[
\pr \colon \rmT_\ell A \rtimes \Gamma_A \to \rmT_\ell C \rtimes \Gamma_C
\]
is surjective.

\begin{proposition}\label{classifying arboreal image technical}
	Let $c = p(b)$, we choose $\beta \in \widehat{T}_b([\ell])$ and write $\gamma = p_{\ast}(\beta) \in \widehat{T}_c([\ell])$.
	Let $s_c \colon \Gamma_C \to \rmT_\ell C \rtimes \Gamma_C$ be the section determined by $\rho_{c,\gamma}$. 
	\begin{enumerate}[label=(\roman*)]
		\item \label{item: classifying image-1} We have $\pr(\im(\rho_{b,\beta})) = \im(\rho_{c,\gamma}) = s_c(\Gamma_C) \cong \Gamma_C.$ 
		
		\item \label{item: classifying image-2} The image of $\rho_{b,\beta}$ is of finite index inside $\pr^{-1}(s_c(\Gamma_C))$. 
		 
		\item \label{item: classifying image-3} If $\kappa_b(\Gal_{K_\infty, A}) = \rmT_\ell B$, then we have equality $\im(\rho_{b,\beta}) = \pr^{-1}(s_c(\Gamma_C))$.
		
		\item \label{item: classifying image-4}		
		The image of $\rho_{b,\beta}$ is commensurable up to conjugacy with $ \rmT_\ell B \rtimes \Gamma_A$  if and only if $c = 0$ in $ C(K)_{\tors} \otimes \Z_\ell$.
	\end{enumerate}
\end{proposition}

\begin{proof}
	The construction of the representations $\rho_{b,\beta}$ and $\rho_{c, \gamma}$ via $\beta$ and respectively $\gamma$, see \cref{semi-direct product embeds in tree},
	implies the equality $\pr(\im(\rho_{b,\beta})) = \im(\rho_{c, \gamma}).$
	Since $c \in C(K)$ is torsion, applying \cref{point torsion iff kummer character vanishes} yields that the arboreal representation $\rho_{c,\gamma} \colon \Gal_K \to \rmT_\ell C \rtimes \Gamma_C$ factors over $\Gamma_C$ meaning $\im(\rho_{c,\gamma}) = s_c(\Gamma_C) \cong \Gamma_C$ and shows \ref{item: classifying image-1}. \\	
	\cref{T_ell B in T_ell A of finite index} tells us that the image of $\kappa_b$ is of finite index in $\rmT_\ell B$. Applying \cref{snake lemma for non abelian groups} to the diagram
	\begin{align} \label{diagram: classifying image}
		\begin{gathered}
			\xymatrix{ 
				1 \ar[r] & 
				\kappa_b(\Gal_{K_{\infty},A}) \ar[r] \ar@{^{(}->}[d] & 
				\rho_{b,\beta}(\Gal_K) \ar[r] \ar@{^{(}->}[d] &  
				\Gamma_A \ar[r] \ar@{=}[d] & 
				1 \\
				1 \ar[r] &
				\rmT_\ell B \ar[r] &
				\pr^{-1}(s_c(\Gamma_C))  \ar[r] &
				\Gamma_A \ar[r] &
				1, 
			}
		\end{gathered}  
	\end{align} 
	gives statement \ref{item: classifying image-2}.
	If $\kappa_b(\Gal_{K_\infty}) = \rmT_\ell B$, the five lemma applied to \eqref{diagram: classifying image} yields statement \ref{item: classifying image-3}.\\
	Taking the trivial branch in $\widehat{T}_0([\ell])=\rmT_\ell C$ which consists of $0$ in each level shows that the arboreal representation is given by 
	\[
	\rho_{0,0} \colon \Gal_K \to \rmT_\ell C \rtimes \Gamma_C, \quad
	\sigma \mapsto (0, \rho_A(\sigma)).
	\]
	In particular, the section
	$
	s_0  \colon \Gamma_C \to \Gal_K \rtimes \Gamma_C, $ 
	$M \mapsto (0,M)
	$
	equals the trivial section which implies $s_0(\Gamma_C) = \Gamma_C$. \\
	According to \cref{classifying arboreal image lemma}, $c = 0 $ in $ C(K)_{\tors} \otimes \Z_\ell$ if and only if $s_c(\Gamma_C)$ and $s_0(\Gamma_C) = \Gamma_C$ are commensurable up to conjugacy.
	Under the surjection $\pr \colon \rmT_\ell A \rtimes \Gamma_A \twoheadrightarrow \rmT_\ell C \rtimes \Gamma_C$, the latter statement is equivalent to $\pr^{-1}(s_c(\Gamma_C))$ being commensurable up to conjugacy with $\pr^{-1}(\Gamma_C) = \rmT_\ell B \rtimes \Gamma_A$.
	Using \ref{item: classifying image-2} which states that $\im(\rho_{b,\beta}) \subseteq \pr^{-1}(s_c(\Gamma_C))$ is of finite index, shows \ref{item: classifying image-4}.
\end{proof}

\begin{proposition}\label{classifying arboreal image varying base points}
	Let $b$, $b' \in A(K)$ and
	$B$, $B'$ be the connected component of the Zariski closure of $\langle b \rangle$ respectively of $\langle b' \rangle.$ 
	Let $p \colon A \to C = A/B$ and $p' \colon A \to C' = A/B'$.
	Denote $c= p(b)$ and $c'= p'(b')$. \\
	The following are equivalent.
	\begin{enumerate}[label=(\roman*)]
		\item \label{item: varying base points-1} 
		The images of $\rho_b$ and $\rho_{b'} \colon \Gal_K \to \rmT_\ell A \rtimes \Gamma_A$  are commensurable up to conjugacy.
		
		\item \label{item: varying base points-2} We have equality of abelian varieties $B = B'$, implying $C= C'$, and $c = c' \in C(K)_{\tors}\otimes \Z_\ell.$
	\end{enumerate}
\end{proposition}

\begin{proof}
	We chose sections $s_c \colon \Gamma_C \to \rmT_\ell C \rtimes \Gamma_C$ and $s_{c'} \colon \Gamma_{C'} \to \rmT_\ell C' \rtimes \Gamma_{C'}$ up to conjugation as explained in the beginning of \cref{sec: proving main theorem-2}. \\	
	If $\im(\rho_b)$ and $\im(\rho_{b'})$ are commensurable up to conjugacy, so are the images of the corresponding Kummer characters $\kappa_b$ and $\kappa_{b'}$.
	Since $\rmT_\ell A$ is abelian, \cref{T_ell B in T_ell A of finite index} implies that $\rmT_\ell B = \rmT_\ell B'$, or equivalently $B=B'$.
	In particular, their quotients $C$ and $C'$ agree.
	On top of that, $\im(\rho_b)$ and $\im(\rho_{b'})$ being commensurable up to conjugacy implies that their images under the surjection 
	\[\pr \colon \rmT_\ell A \rtimes \Gamma_A \to \rmT_\ell C \rtimes \Gamma_C,
	\]
	which are $s_c(\Gamma_C)$ and $s_{c'}(\Gamma_C)$, are commensurable up to conjugacy.
	\cref{classifying arboreal image lemma} states that the latter is equivalent to $c= c' \in C(K)_{\tors} \otimes \Z_\ell$, which shows that \ref{item: varying base points-1} implies \ref{item: varying base points-2}. 
	
	Assume $B = B'$ and $c = c' \in C(K)_{\tors} \otimes \Z_\ell$.
	Applying again \cref{classifying arboreal image lemma}, shows that  $s_c(\Gamma_C)$ and $s_{c'}(\Gamma_{C})$ are commensurable up to conjugacy.
	Thus, $\pr^{-1}(s_c(\Gamma_C))$ is commensurable up to conjugacy with $\pr^{-1}(s_{c'}(\Gamma_{C}))$.
	\cref{classifying arboreal image technical} \ref{item: classifying image-2} states that $\im(\rho_b) \subseteq \pr^{-1}(s_c(\Gamma_C))$ and $\im(\rho_{b'}) \subseteq \pr^{-1}(s_{c'}(\Gamma_{C}))$ are of finite index.
	Hence, $\im(\rho_b)$ and $\im(\rho_{b'})$ are commensurable up to conjugacy.
\end{proof}

\cref{classifying arboreal image varying base points} has the following immediate consequence.

\begin{corollary}
	Let $b$, $b'\in A(K)$ and assume that $b$ is torsion.
	Then the images of the arboreal representations $\rho_b$ and $\rho_{b'}$ are commensurable up to conjugacy if and only if $b'$ is torsion as well and $b = b' \in A(K)_{\tors} \otimes \Z_\ell$.
\end{corollary}

\subsection{Implications over finitely generated fields}\label{sec: proving main theorem-3}

In the following, we will verify that assumptions \ref{ass: torsion} to \ref{ass: inj} of \cref{T_ell B in T_ell A of finite index} are fulfilled for abelian varieties over finitely generated fields. Recall that $K$ is always of characteristic $0$.

\begin{proposition}\label{cohomology V zero iff cohomology T finite}
	Let $G$ be a compact $\ell$-adic analytic group and $T$ a free $\Z_\ell$-module of finite rank. Assume $T$ is a continuous $G$-module and set $V \colonequals T \otimes \Q_\ell$.
	Then $\rmH^1(G, T)$ is a $\Z_\ell$-module of finite type and we can identify $\rmH^1(G,T) \otimes \Q_\ell \xrightarrow{\cong} \rmH^1(G,V)$.
	In particular, $\rmH^1(G, V)$ vanishes if and only if $\rmH^1(G,T)$ is finite.
\end{proposition}

\begin{proof}
	The statement besides the ``in particular-case'' is stated in Proposition 9 of \cite{serre-oeuvres}. We will assume that $\rmH^1(G,T)$ is of finite type and add a sketch of the proof for the remaining statements. 
	We have the exact sequence
	\[0 
	\to T^G 
	\to V^G 
	\to (V/T)^G 
	\to \rmH^1(G,T) 
	\to \rmH^1(G,V)
	\to \rmH^1(G, V/T).\]
	We can write 
	$V = T \otimes \Q_\ell = \colim(T \xrightarrow{\ell \cdot}T \xrightarrow{\ell \cdot}T \xrightarrow{\ell \cdot} \ldots)$.
	Since the continuous group cohomology commutes with colimits in the coefficients, we obtain
	$\rmH^1(G, T) \otimes \Q_\ell \cong \rmH^1(G,V)$. 
	Moreover, using the exact sequence, we have $\rmH^1(G,T)[\ell^\infty] = \coker(V^G \to (V/T)^G)$ and this is finite since $\rmH^1(G,T)$ is of finite type.
	We set $M \colonequals \rmH^1(G,T)$ and have the short exact sequence
	\[
	0\to M_{\mathrm{tors}} \to M \to M/M_{\mathrm{tors}} \equalscolon \widetilde{M} \to 0.
	\]
	The torsion of $M$ equals $\rmH^1(G,T)[\ell^\infty]$ and $\widetilde{M}$ is contained as a lattice in $\rmH^1(G,V)$.	 	
	To show the in particular statement, assume that $\rmH^1(G,T)$ is finite. Then $\widetilde{M}$ has to vanish
	and because $\widetilde{M}$ sits inside $\rmH^1(G,V)$ as a lattice, $\rmH^1(G,V)$ vanishes as well.
	On the other hand, assume $\rmH^1(G,V)$ vanishes. 
	Then $M_{\mathrm{tors}} \xrightarrow{\cong} M = \rmH^1(G,T)$ is finite.
\end{proof}

\begin{theorem}\label{cohomology finite}
	Let $K/\Q$ be a finitely generated field and $A$ an abelian  variety over $K$.
	The first cohomology group $\rmH^1(\Gal(K_\infty/K), \rmT_\ell A)$ is finite.  
\end{theorem}

\begin{proof}
	There exists a normal variety $S/\Q$ of finite type such that the function field of $S$ equals $K$ together with an abelian scheme $\scrA /S$ such that $A = K \times_S \scrA$. 
	Let $s$ be a closed point of $S$. Then its residue field $\kappa(s)$ is a finite extension of $\Q$.
	The monodromy gives rise to $\pi_1(S,s) \to \GL(\rmT_\ell A)$ and we consider the following commutative diagram
	\begin{align*}
		\begin{gathered}
			\xymatrixcolsep{3pc}\xymatrixrowsep{2pc}
			\xymatrix{ 
				\Gal_K \ar@{->>}[d] \ar[r]^-{\rho_{A/K}} & \GL(\rmT_\ell A) \\
				\pi_1(S,s) \ar@{..>}[ur] & \Gal_{\kappa(s)} \ar[u]_-{\rho_{\scrA_s/\kappa(s)}} \ar[l]
			}
		\end{gathered}  
	\end{align*}
	and obtain $\im(\rho_{\scrA_s/\kappa(s)}) \subseteq \im(\rho_{A/K}) \subseteq \GL(\rmT_\ell A).$
	\cite[Corollary 2]{bogomolov-serre} states that given an abelian variety $B$ over a number field $L$ and a natural number $N$ there exists an integer $m \geq 1$ such that for all $n \in \Z$ with $n \equiv 1 \bmod{N^m} $ there is an automorphism in the absolute Galois group of $L$ which acts on $B[N^\infty]$ as multiplication by $n$.
	Since $\kappa(s)$ is a number field, we can apply \cite[Corollary 2]{bogomolov-serre} to the prime $\ell=N$ and obtain a scalar $c \neq 1$ inside $\GL(\rmT_\ell A)$ which is also in the image of $\rho_{\scrA_s/\kappa(s)}$. 
	We embed $\GL(\rmT_\ell A) \subseteq \GL(\rmV_\ell A)$ and consider $c \in \GL(\rmV_\ell A)$.
	Moreover, we have $c \in \im(\rho_{\scrA_s/\kappa(s)}) \subseteq \im(\rho_{A/K}) \cong \Gal(K_\infty/K)$.
	We set $V \colonequals \rmV_\ell A$ and $G_\infty \colonequals \Gal(K_\infty/K).$
	The idea to finish the proof is to apply the inflation-restriction sequence
	to show that $\rmH^1(G_\infty, V) =0$. 
	This is enough because  $G_\infty$ is a compact $\ell$-analytic group and applying \cref{cohomology V zero iff cohomology T finite}
	then gives us that $\rmH^1(G_\infty,\rmT_\ell A)$ is finite. \\
	We denote $1 \neq \langle c \rangle \equalscolon Z \subseteq V$. 
	Since $c \neq 1$ is a scalar, we obtain $\rmH^i(Z,V) = 0$ for all natural numbers $i$.
	Using the inflation-restriction sequence
	\[
	0 \to \rmH^1(G_\infty/Z, V^Z) \to \rmH^1(G_\infty, V) \to \rmH^1(Z,V),
	\]
	concludes the proof.
\end{proof}

\begin{lemma}\label{kernel of kummer character is torsion}
	Let $K$ be a finitely generated field and $A/K$ an abelian variety.
	The kernel of the Kummer map $\delta_{\ell^\infty} \colon A(K) \to \rmH^1(K, \rmT_\ell A)$ is torsion.
	Moreover, the homomorphism $A(K) \otimes \Z_\ell \xrightarrow{\cong} \lim_n A(K)/\ell^nA(K)$ is an isomorphism.
\end{lemma}

\begin{proof}
	Since the Kummer character factors as
	$$\delta_{\ell^\infty}(-) \colon A(K) \to \lim_n A(K)/\ell^nA(K) \hookrightarrow \rmH^1(K, \rmT_\ell A),$$ 
	we can calculate the kernel of $\delta_{\ell^\infty}(-)$ as $\bigcap_n \ell^n A(K)$.	 	
	Putting together Theorem 1 and 2 from \cite{lang-neron} shows that the $K$-rational points of an abelian variety over a finitely generated field $K$ are finitely generated.
	We can write $A(K)$ as $T \times \Z^r$ where $T = A(K)_{\text{tors}}$ is the torsion.
	Consequently, we can calculate the kernel of the Kummer character as
	\[ \bigcap_n \ell^n A(K) 
	= \bigcap_n (\ell^nT \times \ell^n \Z^r)
	= \bigcap_n \ell^n T.\]
	We conclude that the kernel is torsion, more precisely of order coprime to $\ell$.
	It follows that the homomorphism $A(K) \otimes \Z_\ell \to \lim_n A(K)/\ell^nA(K)$ is injective.
\end{proof}

\begin{corollary}
	Suppose $b $ is a $K$-rational point of $A$.
	We set $B$ for the connected component through the origin of the Zariski closure of the subgroup generated by $b$.
	If $K$ is a finitely generated field, then the image of $\kappa_b$ is of finite index inside $\rmT_\ell B$. 
\end{corollary}

\begin{proof}
	The statement follows from \cref{T_ell B in T_ell A of finite index} by verifying that the assumptions $(i)$ to $(iv)$ are fulfilled for
	finitely generated fields of characteristic $0$.
	\cref{cohomology finite} shows that $\rmH^1(\Gal(K_\infty/K), \rmT_\ell A)$ is finite. 
	Gerd Faltings proved in \cite[Theorem 1]{faltingscomplements} that the second and third assumption are fulfilled.
	\cref{kernel of kummer character is torsion} shows that assumption \ref{ass: inj} is satisfied. 
\end{proof}

\begin{lemma}\label{T_ell B = T_ell A iff b generates all}
	The following statements are equivalent
	\begin{enumerate}[label=(\roman*)]
		\item The Tate module $\rmT_\ell B$ is of finite index inside $\rmT_\ell A$.
		\item The $\ell$-adic Tate module of $B$ is equal to the $\ell$-adic Tate module of $A$.
		\item We have equality of the abelian varieties $B = A$.
		\item The subgroup generated by $b$ is Zariski dense in $A$. 
	\end{enumerate}
	If $A$ is a simple abelian variety like an elliptic curve, then the assumptions hold if and only if $b$ is a non-torsion point.
\end{lemma}

\begin{proof}
	Let $C$ be the quotient of $A$ modulo $B$. 
	By construction, the short sequence of abelian varieties 
	$
	0 \to B \to A \to C
	$
	is exact as well as $0 \to \rmT_\ell B \to \rmT_\ell A \to \rmT_\ell C \to 0$.
	Therefore, $\rmT_\ell B\subseteq \rmT_\ell A$ is of finite 
	index if and only if $\rmT_\ell C$ vanishes, meaning $\rmT_\ell A = \rmT_\ell B$, which happens if and only if $C=0$.
	Per definition, $C = 0$ if and only if $A=B$ which directly implies $A = \bzar.$ 
	Assuming the subgroup generated by $b$ is Zariski dense, 
	then $B$ is an abelian subvariety of finite index and we can repeat the argument at the beginning of the proof and realize that their quotient $A/B$ has to vanish. \\
	If $b$ is a torsion point, then $\bzar$ is finite and cannot equal $A$.
	On the other hand, suppose $A$ is a simple abelian variety and $b$ is a $K$-rational point of infinite order.
	Then $B$ consists of more than the trivial point which implies $B = A $.
\end{proof}

\begin{proposition}\label{orbit dense}
	Let $b \in A(K)$ be a $K$-rational point. 
	The subgroup generated by $b$ is Zariski dense inside $A$
	if and only if the forward orbit of $b$ under multiplication by $\ell$ 
	is Zariski dense in $A$.
\end{proposition}

\begin{proof}
	The forward orbit of $b$ under $[\ell]$ is written as $\calO_{[\ell]}(b) = \{\ell^n b \mid n \geq 0\}$ and is contained in $\langle b \rangle$.
	Consequently, it is left to show that $\langle b \rangle$ being dense in $A$ implies that $\calO_{[\ell]}(b)$ is dense in $A$. \\
	Assuming $b$ is non-torsion, we investigate the relation between $\calO_{[\ell]}(b)$ and the Zariski closure of $\langle b \rangle$ below. 
	We denote the Zariski closure of the forward orbit of $b$ by $\calO$ 
	and write $B$ for the connected component through the origin of the Zariski closure of $\langle b \rangle$. 
	The Mordell-Lang conjecture, proven by Faltings \cite{faltings-mordell-lang}, see also \cite[Theorem 3.2]{diophantine-approx},	tells us that we can write $\calO(\overline{K}) \cap \langle b \rangle$ as a finite union of cosets by subgroups of $\langle b \rangle$. 
	Since $b$ is of infinite order, there are infinitely many points in $\calO(\overline{K}) \cap \langle b \rangle$ which implies that at least one of the cosets of $\langle b \rangle$ must contain infinitely many points.
	Hence, one of the cosets is of the form $x + \langle m b \rangle$ for some $0 \neq m \in \Z$ and $x \in A(K)$. 
	Moreover, the point $x$ can be written as $n b$ for some natural number $n$.
	We observe that $\overline{\langle m b \rangle}  \subseteq \overline{\langle b \rangle} $  is of finite index which is equivalent to their connected identity component being the same. 
	Additionally, we have
	\[ nb + \overline{\langle m b \rangle} \subseteq \calO \subseteq \bzar.\]
	We will now assume that $\langle b \rangle$ is Zariski dense in $A$.
	In particular, $b$ is a point of infinite order.
	Additionally, $A$ equals $B$ which we shown is the same as the connected identity component of $\overline{\langle m b \rangle}$.
	Thus, we obtain the chain of inclusions
	\[
	A = nb + A  \subseteq  nb + \overline{\langle m b \rangle} \subseteq \overline{\calO_{[\ell]}(b)}\subseteq \bzar = A,
	 \]
	which turn out to be equalities.
\end{proof}

\begin{theorem}\label{arborealrep open image characterization}
	Let $A$ be an abelian variety over a finitely generated field $K$ and $b \in A(K)$. 
	Assume  $\Gamma$ is a subgroup of  $\GL(\rmT_\ell A)$ such that the image of $\Gal_K \to \GL(\rmT_\ell A)$ is open inside $\Gamma$. 
	The following statements are equivalent.
	\begin{enumerate}[label=(\roman*)]
		\item \label{item: main-open image} The arboreal Galois representation $\rho_{b} \colon \Gal_K \to \rmT_\ell A \rtimes \Gamma$ has an open image.
		
		\item \label{item: main-zariski dense} The subgroup generated by $b$ is Zariski dense inside $A$.
		
		\item \label{item: main-orbit dense} The forward orbit $\calO_{[\ell]}(b) = \{\ell^n b \mid n \geq 0\}$ is Zariski dense in $A$.
	\end{enumerate}
\end{theorem}

\begin{proof}
	Let $B$ be the connected identity component of the Zariski closure of $\langle b \rangle$.
	\cref{arboreal open iff kummer open} tells us that \ref{item: main-open image} is equivalent to the image of $\kappa_b$ being open in $\rmT_\ell A$.
	\cref{T_ell B in T_ell A of finite index} implies that the latter is equivalent to 
	$\rmT_\ell B\subseteq \rmT_\ell A$ being open.
	By \cref{T_ell B = T_ell A iff b generates all}, this is equivalent to $A=B$ which happens if and only if the forward orbit is Zariski dense, see \cref{orbit dense}.
\end{proof}

\begin{remark}
	Looking at the proof, we comment that \cref{arborealrep open image characterization} is also true for abelian varieties over fields of characteristic $0$ which fulfil assumptions \ref{ass: torsion} to  \ref{ass: inj} of \cref{T_ell B in T_ell A of finite index}.
\end{remark}

\begin{theorem}\label{serre open image over fin gen fields}
	Let $E$ be an elliptic curve without CM over a finitely generated field $K$.
	The Galois representation $\Gal_K \to \GL(T_\ell E)$ has an open image. 
\end{theorem}
\begin{proof}
	If $K$ is a number field, this is Serre's famous open image theorem \cite{serre-openimage}, and it is widely known that it can be generalized to finitely generated fields.
	For the sake of completeness, we will provide a sketch for the generalization.\\
	We follow the same idea as in the beginning of the proof of \cref{cohomology finite}. 
	Let $F$ be a maximal number field inside $K$ and $X/F$ a normal scheme such that its function field equals $K = F(X)$.
	We may assume that the elliptic curve $E/K$ spreads out to an abelian scheme $\calE$ over $X$.
	Given a closed point $x$ of $X$, the absolute Galois group of the residue field $\kappa(x)$ is open inside the absolute Galois group of $F$.
	Let $\overline{\eta} \colon \Spec(\overline{K}) \to X$ be a geometric point over the generic one. 
	We write $s_x \colon \Gal(\kappa(x)) \to \pi_1^{\et}(X, \overline{\eta})$ for a section corresponding to $x$.
	The following diagram summarizes the situation
	\begin{align*}
		\begin{gathered}
			\xymatrixcolsep{3pc}\xymatrixrowsep{2pc}
			\xymatrix{ 
				\Gal_K \ar[d]^{\rho_{E/K}} \ar@{->>}[r] &
				\pi_1^{\et}(X, \overline{\eta}) \ar[d]^{\rho_{\calE/X}} &
				\Gal_{\kappa(x)} \ar[l]_{s_x} \ar[d]^{\rho_{\calE_{x}/\kappa(x)}} \\
				\GL(T_\ell E) \ar@{=}[r] &
				\GL(T_\ell \calE_{\overline{\eta}})\ar@{=}[r]^\cong  &
				\GL(T_\ell \calE_{\overline{x}}). 
			}
		\end{gathered}  
	\end{align*}
	We are done if we find a closed point $x$ of $X$ such that  $\calE_x$ has no CM.
	This is sufficient because we can apply Serre's open image theorem over number fields and obtain that $\rho_{\calE_{x}/\kappa(x)} \colon \Gal_{\kappa(x)} \to \GL(T_\ell \calE_{\overline{x}})$ 
	has an open image which implies that $\rho_{E/K} \colon \Gal_K \to \GL(T_\ell E)$ has an open image as well.\\
	We take a look at the $j$-invariant map $j \colon X \to \mathbb{A}^1_F$ which is either constant or dominant.
	If it is constant, then for every closed point $x$ in $X$ we obtain that $\calE_x$ is non-CM.
	Suppose $j \colon X \to \mathbb{A}^1_F$ is dominant.
	The $j$-invariant of an elliptic curves with CM is an algebraic integer i.e. lands in the ring of integers $\calO_{\overline{F}} \subseteq \mathbb{A}^1(\overline{F})$, see \cite[Theorem 6.1]{silverman-adv}.
	Since the map $j$ is dominant, we can find an elliptic curve in the image with $j$-invariant which is not an algebraic integer and hence, the chosen elliptic curve will have no CM. 	 	
\end{proof}

\begin{corollary}
	Suppose $A$ is a simple abelian variety over a finitely generated field $K$ and $b \in A(K)$. 
	Assume $\Gamma$ is a subgroup of  $\GL(\rmT_\ell A)$ such that the image of $\rho_A \colon \Gal_K \to \GL(\rmT_\ell A)$ is open inside $\Gamma$.
	\begin{enumerate}[label=(\alph*)]
		\item The image of the arboreal Galois representation $\rho_{b} \colon \Gal_K \to \rmT_\ell A \rtimes \Gamma$ is open if and only if $b$ is a non-torsion point or equivalently, if and only if the forward orbit of $b$ under the multiplication by $\ell$ is infinite.
		\item In particular, suppose $E$ is an elliptic curve over $K$ without complex multiplication.
		Then the arboreal representation $\rho_{b} \colon \Gal_K \to \rmT_\ell E \rtimes \GL(T_\ell E)$ has an open image if and only if $b$ is a point of infinite order.
	\end{enumerate}
\end{corollary}

\begin{proof}
	The main statement is an immediate consequence of \cref{arborealrep open image characterization} together with \cref{T_ell B = T_ell A iff b generates all}.
	\cref{serre open image over fin gen fields} explains that for elliptic curves without CM over finitely generated fields over $\Q$, one can take $\Gamma$ as the full $\GL(\rmT_\ell E)$.	
\end{proof}

\begin{remark}
	We note that the condition $\bzar = A$ in \cref{arborealrep open image characterization} is independent of the prime $\ell$. \\
	Let $\MT$ be the Mumford-Tate group of $A$ and up to a finite extension of $K$ we can assume that for any prime number $\ell$, the torsion representation $\rho_A \colon \Gal_K \to \GL(\rmT_\ell A)$ factors over $\MT(\Q_\ell)$.
	Assume the Mumford-Tate conjecture holds for $A$ and set 
	$\Gamma_\ell \colonequals \MT(\Q_\ell) \cap \GL(\rmT_\ell A) \subseteq \GL(\rmV_\ell A)$ for any prime $\ell$. \\
	If for one prime the arboreal representation $\rho_{b, \ell^\infty} \colon \Gal_K \to \rmT_\ell A \rtimes \Gamma_\ell$  has an open image, then for every prime $p$, the image of the $p$-adic arboreal representation $\rho_{b,p^\infty} \colon \Gal_K \to \rmT_p A \rtimes \Gamma_p$ is open. 
\end{remark}

\bibliographystyle{amsalpha}
\bibliography{literature_openimage}
\end{document}